\documentclass[11pt,a4paper]{amsart}
\usepackage[T1]{fontenc}
\usepackage[utf8]{inputenc}
\usepackage{lmodern,amsmath,amssymb,amsthm,mathtools}
\usepackage[margin=26mm]{geometry}
\usepackage{microtype}
\usepackage{tikz,pgfplots,graphicx}
\pgfplotsset{compat=1.18}
\definecolor{navy}{HTML}{17365D}
\definecolor{teal}{HTML}{087F8C}
\definecolor{slate}{HTML}{526173}
\definecolor{light}{HTML}{EDF3F9}
\usetikzlibrary{arrows.meta,intersections,calc,positioning}
\usepackage{needspace}
\usepackage[hidelinks]{hyperref}
\hypersetup{pdftitle={Multiplicity for nonhomogeneous Kirchhoff equations with a prescribed source},pdfauthor={Joao R. Santos Junior}}
\numberwithin{equation}{section}
\newtheorem{theorem}{Theorem}[section]
\newtheorem{maintheorem}{Theorem}

\newtheorem{proposition}[theorem]{Proposition}
\newtheorem{lemma}[theorem]{Lemma}
\newtheorem{corollary}[theorem]{Corollary}
\theoremstyle{remark}
\newtheorem{remark}[theorem]{Remark}
\newtheorem{example}[theorem]{Example}
\newcommand{\Om}{\Omega}
\newcommand{\R}{\mathbb R}
\newcommand{\Hone}{H_0^1(\Om)}
\title[Multiplicity with a prescribed source]{Multiplicity for nonhomogeneous Kirchhoff equations with a prescribed source}
\author{Jo\~ao R. Santos J\'unior}
\address{Faculdade de Matem\'atica, Instituto de Ci\^encias Exatas e Naturais,
Universidade Federal do Par\'a, Avenida Augusto Corr\^ea 01,
66075-110, Bel\'em, PA, Brazil}
\email{joaojunior@ufpa.br}
\thanks{The author was partially supported by CNPq (Brazil) through Research Productivity Grant No.~304340/2025-1.}
\date{}

\usepackage{etoolbox}
\AtBeginDocument{%
  \setlength{\parskip}{3pt plus 0.6pt minus 0.4pt}%
  \setlength{\abovedisplayskip}{9pt plus 2pt minus 2pt}%
  \setlength{\belowdisplayskip}{9pt plus 2pt minus 2pt}%
  \setlength{\abovedisplayshortskip}{5pt plus 1pt minus 1pt}%
  \setlength{\belowdisplayshortskip}{7pt plus 1pt minus 1pt}%
  \setlength{\textfloatsep}{16pt plus 3pt minus 2pt}%
  \clubpenalty=10000
  \widowpenalty=10000
  \displaywidowpenalty=10000
  \predisplaypenalty=10000
  \postdisplaypenalty=5000
  \interdisplaylinepenalty=10000
  \raggedbottom
}
\pretocmd{\section}{\Needspace{7\baselineskip}}{}{}
\pretocmd{\subsection}{\Needspace{6\baselineskip}}{}{}
\BeforeBeginEnvironment{maintheorem}{\Needspace{6\baselineskip}}
\BeforeBeginEnvironment{theorem}{\Needspace{5\baselineskip}}
\BeforeBeginEnvironment{lemma}{\Needspace{5\baselineskip}}
\BeforeBeginEnvironment{proposition}{\Needspace{5\baselineskip}}
\BeforeBeginEnvironment{corollary}{\Needspace{5\baselineskip}}
\BeforeBeginEnvironment{example}{\Needspace{5\baselineskip}}

\begin{document}
\begin{abstract}
We study the existence and multiplicity of classical solutions for a nonhomogeneous Kirchhoff equation with a prescribed source. When the coefficients are positive constants, the problem has a unique solution, even if the source changes sign. We show that this conclusion may fail when the coefficients depend on the spatial variable. More precisely, we construct smooth positive coefficients and a smooth sign-changing source for which the problem has exactly three nondegenerate solutions. This answers the multiplicity question left open in the earlier uniqueness analysis. Our approach consists in associating each solution with a root of a scalar equation for its Dirichlet energy. This correspondence also allows us to characterize the coefficients for which uniqueness holds for every source and to determine the exact number of solutions when a fixed source is multiplied by a positive parameter. We further describe the behavior of the solutions for small and large values of this parameter and near nondegenerate turning points.

\end{abstract}
\maketitle
\enlargethispage{2pt}

\section{Introduction}

The classical Kirchhoff law $M(t)=a+bt$, with $a,b>0$, originates in the model for vibrating elastic strings introduced by Kirchhoff~\cite{Kirchhoff} and accounts for the dependence of the tension of an elastic string on its total deformation. Its stationary Dirichlet problem takes the form
\[
-M\!\left(\int_\Om |\nabla u|^2\,dx\right)\Delta u=h(x)
\quad\text{in }\Om,\qquad u=0\quad\text{on }\partial\Om,
\]
where the prescribed source $h$ is independent of the displacement $u$. An early result directly relevant to this problem is due to Alves, Corr\^ea and Ma~\cite[Theorem~1]{ACM} (2005). They considered a general continuous law $M(t)\ge m_0>0$ and a nonnegative, nonzero H\"older continuous source. If $v$ solves $-\Delta v=h$ with zero boundary values, their result identifies positive solutions with the positive roots of
\[
M(t)\sqrt t=\|\nabla v\|_2.
\]
In particular, for the classical affine law, $t\mapsto(a+bt)\sqrt t$ increases strictly from zero to infinity. Existence and uniqueness of a positive solution therefore follow as a corollary of their general result. Their prescribed-source theorem does not treat sources that change sign.

For the same affine law with constant coefficients, Precup and Stan~\cite[Theorem~3]{PS} (2022) established existence and uniqueness of a weak solution for every $h\in H^{-1}(\Om)$, together with continuity of the solution operator into $H_0^1(\Om)$. Thus no sign restriction is required. The underlying rigidity is also visible directly: writing $t=\|\nabla u\|_2^2$ and $K=\|\nabla v\|_2^2$, one obtains $u=v/(a+bt)$ and
\[
t(a+bt)^2=K.
\]
The left-hand side is strictly increasing on $[0,\infty)$, whatever the sign of the source. Earlier, Chipot, Valente and Vergara Caffarelli~\cite[Theorem~3.2]{CVC} (2003) had obtained a scalar correspondence for stationary problems with a general spatially independent diffusion law. For such laws, multiple roots can arise from the choice of $M$ itself; the positive affine law fixes this dependence and enforces uniqueness.

The situation becomes more delicate when the elastic properties vary in space. The corresponding affine law is $M(x,t)=a(x)+b(x)t$; its one-dimensional interpretation describes a string made of nonhomogeneous material, as discussed in~\cite[Section~2]{FMSS}. In this setting we consider
\begin{equation}\label{P}
\begin{cases}
-\left(a(x)+b(x)\displaystyle\int_\Om|\nabla u|^2\,dx\right)\Delta u=h(x)&\text{in }\Om,\\
u=0&\text{on }\partial\Om.
\end{cases}
\end{equation}
Throughout the paper, $\Om\subset\R^N$, $N\ge2$, is a bounded connected domain of class $C^{2,\gamma}$, $0<\gamma<1$, the coefficients $a,b\in C^{2,\gamma}(\overline\Om)$ are strictly positive, and $h\in C^{0,\gamma}(\overline\Om)$. All functions and spaces are real. We write
\[
X=\{u\in C^{2,\gamma}(\overline\Om):u|_{\partial\Om}=0\},
\qquad c=\frac ab,\qquad
c_L=\min_{\overline\Om}c,\quad c_M=\max_{\overline\Om}c.
\]
The space $X$ carries its $C^{2,\gamma}$ norm, $\lambda_1>0$ denotes the first Dirichlet eigenvalue of $-\Delta$, and $\|\cdot\|_2$ is the $L^2(\Om)$ norm.

A foundational treatment of this spatially nonhomogeneous problem was given by Figueiredo, Morales-Rodrigo, Santos J\'unior and Su\'arez~\cite[Section~3]{FMSS} (2014). They proved existence for every prescribed source in $L^\infty(\Om)$, including sign-changing sources, and uniqueness when the source has one sign. For existence, they freeze the energy at $t\ge0$, solve the resulting linear Dirichlet equation, and find a fixed point of the continuous, bounded map $t\mapsto\|\nabla u_t\|_2^2$. Uniqueness for one-sign sources follows from the maximum principle and an energy comparison. The sign assumption is needed for this latter argument, not for existence. The affine spatially dependent equation has also been studied from the viewpoint of optimal control; see~\cite{DFGM,HHS}.

Redwan, Santos J\'unior and Su\'arez~\cite{RSS} (2017) subsequently proved existence and uniqueness for sign-changing H\"older sources under conditions on $c=a/b$. Their argument establishes properness of the nonlinear operator and invertibility of its derivative, then applies the local and global inverse theorems. Thus it yields both existence and uniqueness. A constant ratio $c$ suffices, even when $a,b$ vary. For nonconstant $c$, they obtain the same conclusion if
\begin{equation}\label{old-i}
\Delta c\ge\frac{2|\nabla c|^2}{c}\quad\text{in }\Om.
\end{equation}
If instead
\begin{equation}\label{old-ii-diff}
\Delta c<\frac{2|\nabla c|^2}{c}\quad\text{on a nonempty open subset of }\Om,
\end{equation}
their sufficient condition is
\begin{equation}\label{old-bound}
\frac{\|\nabla c\|_\infty c_M}{\sqrt{\lambda_1}\,c_L^2}\le\frac32.
\end{equation}
They explicitly leave open the number of solutions when the source changes sign,~\eqref{old-ii-diff} holds, and the quotient in~\eqref{old-bound} is large. Existence was already known; the unresolved issue was whether uniqueness survives or multiplicity can occur.

The principal objective of this paper is to answer that question. We construct smooth positive coefficients and a smooth sign-changing source for which~\eqref{P} has exactly three nondegenerate solutions, while the quotient in~\eqref{old-bound} is arbitrarily large. This gives a multiplicity phenomenon in the very regime left open in~\cite{RSS}, and shows that the failure of the earlier sufficient estimate can correspond to an actual loss of uniqueness.

The striking feature is that this multiplicity occurs while the Kirchhoff law remains positive, affine and strictly increasing in the Dirichlet energy. With constant coefficients, these same structural properties enforce uniqueness for every prescribed source, even one that changes sign. Spatial heterogeneity can therefore change the number of solutions qualitatively: a single prescribed load may admit three distinct equilibria, although its homogeneous counterpart admits only one. The mechanism is the spatial variation of the ratio $a/b$, without any nonlinear dependence of the source on the unknown. This identifies a genuine distinction between homogeneous and nonhomogeneous affine Kirchhoff equations and explains the significance of the question raised in~\cite{RSS}. Variation of $a/b$ and a change of sign of $h$ are necessary for multiplicity, but neither their conjunction nor violation of~\eqref{old-bound} is asserted to be sufficient.

Beyond this construction, we characterize exactly which coefficients ensure uniqueness for every source, through an auxiliary Dirichlet eigenvalue. For each fixed source direction, we also determine the complete solution count as its amplitude varies. These results distinguish a condition on the coefficients valid for all data from the number of solutions associated with a particular datum. We state the three main results below.

\subsection{Main results}

Our first result answers the multiplicity question discussed above. A solution is called nondegenerate if its linearized Dirichlet operator is an isomorphism from $X$ onto $C^{0,\gamma}(\overline\Om)$.

\begin{maintheorem}[Multiplicity]\label{realization-three}
Let $\Om=B_1(0)\subset\R^N$, $N\ge2$. For every $L>3/2$, there are smooth strictly positive coefficients $a,b$ and a smooth sign-changing source $h$ such that~\eqref{P} has exactly three classical solutions, all nondegenerate and with distinct energies, while~\eqref{old-ii-diff} holds and
\begin{equation}\label{realization-bound}
\frac{\|\nabla(a/b)\|_\infty(a/b)_M}
{\sqrt{\lambda_1}(a/b)_L^2}>L.
\end{equation}
\end{maintheorem}

The preceding theorem shows that a prescribed source can give rise to exactly three solutions, even though the dependence of the coefficient on the Dirichlet energy is affine and strictly increasing. Notice also that the quantity in~\eqref{realization-bound} can be made arbitrarily large. The construction therefore lies in the regime not covered by the sufficient uniqueness condition~\eqref{old-bound}.

It is then natural to ask which coefficients still ensure uniqueness for every source. To state our next result, we introduce an auxiliary eigenvalue problem. Its connection with the original equation will be established in Lemma~\ref{identity}.

Fix the coefficients $a$ and $b$. For each $t>0$, define
\begin{equation}\label{Wt}
W_t=\frac{t^2|\nabla c|^2}{(c+t)^2(c+3t)^2},\qquad
\mathcal Q_t(z)=\int_\Om|\nabla z|^2\,dx-\int_\Om W_tz^2\,dx,
\end{equation}
and let
\begin{equation}\label{kappa}
\kappa(t)=\inf_{z\in\Hone\setminus\{0\}}
\frac{\mathcal Q_t(z)}{\|z\|_2^2}
\end{equation}
be the first Dirichlet eigenvalue of $-\Delta-W_t$.

\begin{maintheorem}[Spectral characterization]\label{main}
Under the standing assumptions on $\Om,a,b$, the following are equivalent:
\begin{enumerate}
\item For every $h\in C^{0,\gamma}(\overline\Om)$, problem~\eqref{P} has exactly one classical solution.
\item $\kappa(t)\ge0$ for every $t>0$.
\end{enumerate}
If $\kappa(t_0)<0$ for some $t_0>0$, there are a sign-changing source $h_*\in C^{0,\gamma}(\overline\Om)$ and $0<s_-<s_+$ such that the equation with datum $s h_*$ has at least three classical solutions with distinct energies for every $s\in(s_-,s_+)$. The coefficients $a,b$ remain fixed.
\end{maintheorem}

Theorem~\ref{main} concerns uniqueness for all sources. We now fix a nonzero function $h$ and ask how the number of solutions changes when $h$ is replaced by $s h$, with $s>0$. For each $t\ge0$, let $w_t$ be the solution of the linear problem below and define its energy $F_h(t)$ and the function $R_h(t)$ by
\begin{equation}\label{intro-curve}
-\Delta w_t=\frac{h/b}{c+t},\quad w_t|_{\partial\Om}=0,
\qquad F_h(t)=\|\nabla w_t\|_2^2,\quad R_h(t)=\frac{t}{F_h(t)}.
\end{equation}
The role of these functions is simple. If $t$ is the energy of a solution with source $s h$, then that solution must be $s w_t$. Its energy is therefore $s^2F_h(t)$, so it solves the nonlocal problem precisely when $R_h(t)=s^2$. In particular, counting solutions amounts to counting intersections with a horizontal line. The next theorem makes this observation precise, including the case in which different extrema have the same value.

\begin{maintheorem}[Number of solutions]\label{count}
Fix $h\in C^{0,\gamma}(\overline\Om)\setminus\{0\}$. Then:
\begin{enumerate}
\item The curve $R_h$ has finitely many critical points. Its strict local extrema occur in the order
\[
0<\alpha_1<\beta_1<\cdots<\alpha_k<\beta_k,
\]
where $\alpha_j$ is a local maximum and $\beta_j$ is the next local minimum. If there are no strict local extrema, we take $k=0$. Define
\begin{equation}\label{sharp-levels}
s_j^-:=\sqrt{R_h(\beta_j)},\qquad s_j^+:=\sqrt{R_h(\alpha_j)}.
\end{equation}
\item For the numbers in~\eqref{sharp-levels}, one has $0<s_j^-<s_j^+$. For every $s>0$, the number $N_h(s)$ of distinct classical solutions with source $s h$ is finite and satisfies
\begin{equation}\label{exact-count}
N_h(s)=1+2D_h(s)+E_h(s),
\end{equation}
where $D_h(s)$ counts the intervals whose interior contains $s$, and $E_h(s)$ counts their endpoints equal to $s$, with repetitions when distinct extrema have the same value. More precisely,
\begin{align}
D_h(s)&:=\#\{j:s_j^-<s<s_j^+\},\label{Dcount}\\
E_h(s)&:=\#\{j:s=s_j^-\}+\#\{j:s=s_j^+\}.\label{Ecount}
\end{align}
\item In particular, $1\le N_h(s)\le2k+1$. The count is constant on each connected component of $(0,\infty)\setminus\{s_j^-,s_j^+:1\le j\le k\}$ and is odd outside this finite set. If $k=0$, it equals one for every $s>0$.
\end{enumerate}
\end{maintheorem}

The amplitudes admitting multiple solutions consequently form a finite union of closed intervals. Their boundary counts depend on the number of extrema at the corresponding level. A single maximum--minimum pair gives the pattern $1,2,3,2,1$, without a nondegeneracy assumption on those extrema.

\subsection{Outline of the approach}

The proofs are based on the correspondence between solutions of~\eqref{P} and roots of $R_h(t)=s^2$. The first difficulty is to determine when $R_h$ is increasing. In Lemma~\ref{identity}, we express the sign of its derivative through the quadratic form associated with $-\Delta-W_t$. This gives the characterization in Theorem~\ref{main}. For a fixed source, the same correspondence gives the counting formula in Theorem~\ref{count}.

To prove Theorem~\ref{realization-three}, we construct two solutions with prescribed energies and then obtain a third one by the intermediate value theorem. At this point, however, further solutions may still exist. We therefore study the limit of the scalar functions arising from the construction and control both the functions and their derivatives. This allows us to exclude additional roots and to prove that the three solutions are nondegenerate.

The analysis also yields uniqueness for sufficiently small and sufficiently large source amplitudes, with asymptotic expansions in the classical norm (Theorem~\ref{amplitudes} and Corollary~\ref{profiles}). Proposition~\ref{linearization} identifies singular linearizations through the scalar derivative, and Proposition~\ref{fold} describes the two local branches near each nondegenerate turning point.

For broader context, Kirchhoff problems with reaction terms depending on the unknown are discussed in~\cite{Ma,PZ,MZ,LLS,Massa}; comparison principles and related nonlocal solution structures are considered in~\cite{GMI,FS,ST}.

The paper is organized as follows. In Section~\ref{sec:scalar}, we introduce the auxiliary linear problems and establish the correspondence with the original equation. Section~\ref{sec:alternative} is devoted to the uniqueness criterion and its consequences. In Section~\ref{sec:counts}, we determine the number of solutions and describe their behavior for small and large values of $s$. Section~\ref{sec:linearization} studies the linearized equation and the solutions near a turning point. Finally, Section~\ref{sec:ball} provides the construction with exactly three solutions, and Section~\ref{sec:conclusion} presents some further questions.

\section{Scalar reduction and the solution curve}\label{sec:scalar}

Let $A^{-1}$ denote the inverse of the Dirichlet Laplacian. Thus $A^{-1}:H^{-1}(\Om)\to\Hone$ is bounded, and Schauder theory also gives a bounded inverse from $C^{0,\gamma}(\overline\Om)$ into $X$.
We use the norm $\|v\|_{H_0^1}:=\|\nabla v\|_2$ and its dual norm on $H^{-1}(\Om)$. With these norms the weak Dirichlet problem gives
\[
\|A^{-1}f\|_{H_0^1}\le\|f\|_{H^{-1}}.
\]
Indeed, testing $-\Delta v=f$ with $v$ gives
$\|\nabla v\|_2^2=\langle f,v\rangle\le\|f\|_{H^{-1}}\|\nabla v\|_2$.
The weak and Schauder inverses agree on H\"older continuous data by uniqueness of the weak solution. We will therefore use the same notation for both.

We distinguish two scalar variables throughout: $s>0$ multiplies the prescribed source, whereas $t\ge0$ represents the Dirichlet energy of a possible solution. For each fixed $t$, the function $w_t$ solves a linear Dirichlet problem. Its energy $F_h(t)$ need not equal $t$; the consistency condition is $s^2F_h(t)=t$. Thus $R_h(t)$ is the squared amplitude required for the auxiliary solution at energy parameter $t$ to solve the nonlocal equation. Dots on $w_t$ and primes on $F_h,R_h$ denote differentiation in $t$; spatial derivatives are written as $\nabla$ or $\Delta$.

The nonlocal equation can be reduced without approximation to a scalar equation for the Dirichlet energy. This correspondence preserves the exact number of solutions and provides the analytic curve used throughout the paper.

\begin{lemma}\label{reduction}
Fix $h\ne0$ and put $g=h/b$. For $t\ge0$, let $w_t\in X$ solve
\begin{equation}\label{aux}
-\Delta w_t=\frac{g}{c+t},\qquad w_t|_{\partial\Om}=0.
\end{equation}
Define
\begin{equation}\label{FR}
F_h(t)=\|\nabla w_t\|_2^2,\qquad R_h(t)=\frac{t}{F_h(t)}.
\end{equation}
For every $s>0$, the solutions of \eqref{P} with datum $s h$ correspond bijectively to the roots of
\begin{equation}\label{scalar}
t=s^2F_h(t),\quad\text{or equivalently}\quad R_h(t)=s^2.
\end{equation}
The solution associated with a root $t$ is $u=s w_t$, and its energy is $t$.
Moreover, $F_h(t)>0$, $R_h(0)=0$, $R_h(t)\to\infty$, and $R_h$ is real analytic in a neighborhood of every $t\ge0$. In particular, a solution exists for every $s>0$.
\end{lemma}

\begin{proof}
The denominator in \eqref{aux} is positive, so the linear problem has exactly one solution. Its right-hand side is nonzero because $h\ne0$, and hence $F_h(t)>0$.
If $u$ solves the equation with datum $s h$ and $t=\|\nabla u\|_2^2$, division by $b(c+t)$ gives $-\Delta u=s g/(c+t)$. Thus $u=s w_t$ and $t=s^2F_h(t)$. Conversely, a root of \eqref{scalar} gives $u=s w_t$ with the required energy and hence solves the original equation. The energy is determined by the solution, so this correspondence is injective.

Testing \eqref{aux} with $w_t$, then applying Cauchy--Schwarz and Poincar\'e, gives
\[
F_h(t)=\int_\Om\frac{g w_t}{c+t}\,dx
\le\frac{\|g\|_2\|w_t\|_2}{c_L+t}
\le\frac{\|g\|_2}{\sqrt{\lambda_1}(c_L+t)}F_h(t)^{1/2}.
\]
Division by $F_h(t)^{1/2}>0$ yields
\begin{equation}\label{Fbound}
\|\nabla w_t\|_2\le\frac{\|g\|_2}{\sqrt{\lambda_1}(c_L+t)},\qquad
F_h(t)\le\frac{\|g\|_2^2}{\lambda_1(c_L+t)^2}.
\end{equation}
Thus $F_h(t)\to0$ and $R_h(t)\to\infty$. Continuity and $R_h(0)=0$ give a root for each positive level $s^2$.

For analyticity, fix $t_0\ge0$. For $\eta$ sufficiently small, the series
\[
\frac1{c+t_0+\eta}=
\frac1{c+t_0}\sum_{j=0}^\infty\left(-\frac{\eta}{c+t_0}\right)^j
\]
converges in the Banach algebra $C^{0,\gamma}(\overline\Om)$. Application of the bounded inverse of $-\Delta$ proves analyticity of $w_t$ in $X$. The energy is a continuous quadratic functional, so $F_h$ is real analytic. Since $F_h>0$, the same holds for $R_h$.
At $t_0=0$, the neighborhood can be chosen inside $(-c_L,\infty)$, where the denominators remain positive; hence analyticity at the endpoint means analyticity on an open interval containing zero.
\end{proof}

Differentiating the auxiliary Dirichlet problem gives both the derivative of the energy and estimates uniform in the energy parameter. These formulas will control the endpoint regimes and connect the scalar curve to a spectral quadratic form.

\begin{lemma}\label{derivative}
For $h\ne0$, the derivative $\dot w_t$ satisfies
\begin{equation}\label{wprime}
-\Delta\dot w_t=-\frac{g}{(c+t)^2},\qquad \dot w_t|_{\partial\Om}=0,
\end{equation}
and
\begin{align}
F_h'(t)&=2\int_\Om\nabla w_t\cdot\nabla\dot w_t\,dx
=-2\int_\Om\frac{w_t g}{(c+t)^2}\,dx
=2\int_\Om\frac{w_t\Delta w_t}{c+t}\,dx,\label{Fprime}\\
|F_h'(t)|&\le\frac{2\|g\|_2^2}{\lambda_1(c_L+t)^3}.\label{Fprimebound}
\end{align}
\end{lemma}
\begin{proof}
Differentiation is valid by Lemma~\ref{reduction}. The boundary trace of the derivative is zero. The first identity is differentiation of the energy; testing \eqref{wprime} with $w_t$ proves the second. Equation \eqref{aux} proves the third. Testing \eqref{wprime} with $\dot w_t$ gives
\[
\|\nabla\dot w_t\|_2\le\frac{\|g\|_2}{\sqrt{\lambda_1}(c_L+t)^2}.
\]
Combine this with \eqref{Fbound} and Cauchy--Schwarz.
\end{proof}

For later use, if $h$ has one sign, then so does $g$, and the maximum principle gives the same sign for $w_t$. Consequently $w_tg\ge0$, and~\eqref{Fprime} gives $F_h'(t)\le0$. Thus $R_h'(t)=(F_h-tF_h')/F_h^2>0$. This proves uniqueness for every amplitude in the one-sign case and explains why a source producing multiplicity must change sign.

\section{A criterion for uniqueness for every source}\label{sec:alternative}

\subsection{An identity for the derivative of the scalar function}\label{sec:spectral}
The potential, quadratic form and principal eigenvalue are defined in~\eqref{Wt}--\eqref{kappa}. We first justify the eigenfunction used below. Fix $t>0$ and normalize a minimizing sequence $(z_n)$ by $\|z_n\|_2=1$. Since $W_t$ is bounded,
\[
\|\nabla z_n\|_2^2
=\mathcal Q_t(z_n)+\int_\Om W_tz_n^2\,dx
\le\mathcal Q_t(z_n)+\|W_t\|_\infty,
\]
so the sequence is bounded in $\Hone$. After passage to a subsequence it converges weakly in $\Hone$ and strongly in $L^2$ to a function $z$ with $\|z\|_2=1$. Strong $L^2$ convergence gives convergence of the potential term, and weak lower semicontinuity gives a minimizer. Replacing $z$ by $|z|$ preserves its Rayleigh quotient, so we may take $z\ge0$.

The Euler equation is $-\Delta z=(W_t+\kappa(t))z$. Starting with $z\in L^2$, global $W^{2,p}$ estimates and Sobolev embeddings can be iterated, since the potential is bounded and the boundary is $C^{2,\gamma}$. They give $z\in W^{2,p}(\Om)$ for every finite $p$. For $p>N$, this implies $z\in C^{1,\delta}(\overline\Om)$ for some $\delta>0$, hence $z\in C^{0,\gamma}(\overline\Om)$. Since $W_t\in C^{0,\gamma}$, Schauder regularity yields $z\in X$. Finally choose $M\ge0$ with $W_t+\kappa(t)+M\ge0$. Then $(-\Delta+M)z\ge0$, and the strong maximum principle gives $z>0$ in the connected domain $\Om$.

\begin{lemma}\label{identity}
For every $h\ne0$ and $t>0$, set
\begin{equation}\label{zt}
z_t=\sqrt{\frac{c+3t}{c+t}}\,w_t.
\end{equation}
Then
\begin{equation}\label{key}
F_h(t)-tF_h'(t)=\mathcal Q_t(z_t),\qquad
R_h'(t)=\frac{\mathcal Q_t(z_t)}{F_h(t)^2}.
\end{equation}
\end{lemma}
\begin{proof}
Fix $t>0$ and abbreviate $w=w_t$. From \eqref{Fprime},
\[
F_h-tF_h'=\int_\Om|\nabla w|^2\,dx-
2t\int_\Om\frac{w\Delta w}{c+t}\,dx.
\]
Since $w=0$ on the boundary, integration by parts gives
\[
\int_\Om\frac{w\Delta w}{c+t}\,dx
=-\int_\Om\frac{|\nabla w|^2}{c+t}\,dx+
\int_\Om\frac{w\nabla w\cdot\nabla c}{(c+t)^2}\,dx.
\]
Therefore, putting $p_t=(c+3t)/(c+t)$,
\begin{equation}\label{quadratic}
F_h-tF_h'
=\int_\Om p_t|\nabla w|^2\,dx-
2t\int_\Om\frac{w\nabla w\cdot\nabla c}{(c+t)^2}\,dx.
\end{equation}
The change of unknown $z_t=\sqrt{p_t}\,w$ is chosen to absorb the weight in the leading gradient term. In fact,
\[
\nabla p_t=-\frac{2t\nabla c}{(c+t)^2},\qquad
\nabla z_t=\sqrt{p_t}\,\nabla w
-\frac{t w\nabla c}{\sqrt{p_t}(c+t)^2}.
\]
Squaring this expression gives
\[
|\nabla z_t|^2
=p_t|\nabla w|^2-\frac{2t w\nabla w\cdot\nabla c}{(c+t)^2}
+\frac{t^2w^2|\nabla c|^2}{p_t(c+t)^4}.
\]
The last term is precisely $W_tz_t^2$, because
$p_t(c+t)^4=(c+3t)(c+t)^3$ and $z_t^2=p_tw^2$.
Subtracting it and integrating proves the first identity in~\eqref{key}.
All integrations by parts are legitimate for $w\in X$; moreover the positive $C^{2,\gamma}$ multiplier preserves the zero boundary trace. Finally,
$R_h'=(F_h-tF_h')/F_h^2$ proves the second identity.
\end{proof}

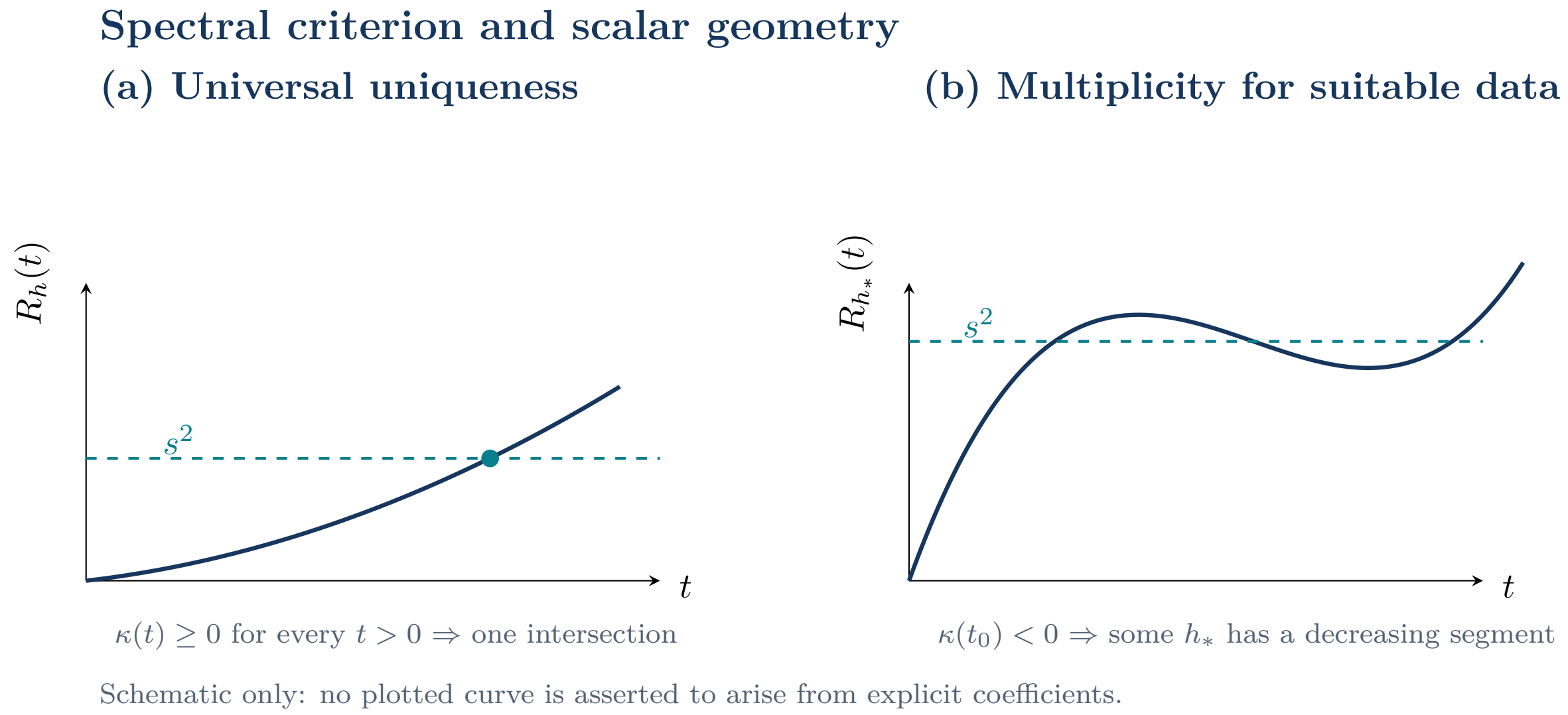
\begin{figure}[tbp]
\centering
\resizebox{\linewidth}{!}{%
\begin{tikzpicture}[font=\sffamily\small,>=Latex]
\node[anchor=west,font=\bfseries\large,text=navy] at (0,5.5) {Spectral criterion and scalar geometry};
\begin{scope}[shift={(0,0)}]
\node[anchor=west,font=\bfseries,text=navy] at (0,4.9) {(a) Universal uniqueness};
\begin{axis}[at={(0,0)},anchor=south west,width=7.3cm,height=4.55cm,xmin=0,xmax=5,ymin=0,ymax=5.6,axis lines=left,xtick=\empty,ytick=\empty,xlabel={$t$},ylabel={$R_h(t)$},xlabel style={at={(axis description cs:1.01,-.02)},anchor=west},ylabel style={at={(axis description cs:-.04,1)},anchor=south},clip=false]
\addplot[navy,very thick,domain=0:4.65,samples=120]{.25*x+.115*x^2};
\addplot[teal,dashed,thick,domain=0:5]{2.3};
\node[teal,anchor=west] at (axis cs:0.55,2.65) {$s^2$};
\addplot[only marks,mark=*,mark size=2.3pt,teal] coordinates {(3.52,2.3)};
\end{axis}
\node[anchor=west,text=slate,font=\scriptsize] at (.15,-.55) {$\kappa(t)\geq0$ for every $t>0$ $\Rightarrow$ one intersection};
\end{scope}
\begin{scope}[shift={(8.2,0)}]
\node[anchor=west,font=\bfseries,text=navy] at (0,4.9) {(b) Multiplicity for suitable data};
\begin{axis}[at={(0,0)},anchor=south west,width=7.3cm,height=4.55cm,xmin=0,xmax=5,ymin=0,ymax=5.6,axis lines=left,xtick=\empty,ytick=\empty,xlabel={$t$},ylabel={$R_{h_*}(t)$},xlabel style={at={(axis description cs:1.01,-.02)},anchor=west},ylabel style={at={(axis description cs:-.04,1)},anchor=south},clip=false]
\addplot[navy,very thick,domain=0:5.35,samples=150]{.25*x^3-2.25*x^2+6*x};
\addplot[teal,dashed,thick,domain=0:5]{4.5};
\node[teal,anchor=west] at (axis cs:0.35,4.85) {$s^2$};
\end{axis}
\node[anchor=west,text=slate,font=\scriptsize] at (.15,-.55) {$\kappa(t_0)<0$ $\Rightarrow$ some $h_*$ has a decreasing segment};
\end{scope}
\node[anchor=west,text=slate,font=\scriptsize] at (0,-1.15) {Schematic only: no plotted curve is asserted to arise from explicit coefficients.};
\end{tikzpicture}
}
\caption{Schematic interpretation of the spectral alternative in Theorem~\ref{main}. Left: a monotone scalar response gives a unique intersection at each positive level. Right: failure of the universal criterion permits the construction of suitable data with nonmonotone scalar response and multiple intersections. The right panel is existential, not a statement that every source yields multiplicity; neither panel represents computed data.}
\label{fig:spectral-geometry}
\end{figure}

\subsection{The spectral alternative and its consequences}
The identity separates the coefficients from the prescribed source. Nonnegative spectra control every source, whereas a negative eigenvalue produces a source with multiplicity.
\begin{proof}[Proof of Theorem~\ref{main}]
\emph{Nonnegative spectrum implies uniqueness for every datum.}
The case $h=0$ is immediate: positivity of the coefficient implies $\Delta u=0$, hence $u=0$. Suppose $h\ne0$. If $\kappa(t)\ge0$ for every $t>0$, then $\mathcal Q_t(z)\ge0$ for every $z\in\Hone$. Lemma~\ref{identity} gives $R_h'(t)\ge0$, so $R_h$ is nondecreasing.
It is in fact strictly increasing. If $R_h(t_1)=R_h(t_2)$ with $t_1<t_2$, monotonicity forces constancy on $[t_1,t_2]$. Real analyticity then forces constancy throughout the connected interval $(0,\infty)$, contradicting $R_h(0)=0$ and $R_h(t)\to\infty$. Hence every positive level is attained exactly once. Lemma~\ref{reduction}, with $s=1$, proves uniqueness.

\emph{A negative eigenvalue produces a datum with multiplicity.}
Suppose $\kappa(t_0)<0$, and choose a positive principal eigenfunction $z_0\in X$ such that
\[
-\Delta z_0-W_{t_0}z_0=\kappa(t_0)z_0.
\]
Define
\begin{equation}\label{hstar}
w_*=\sqrt{\frac{c+t_0}{c+3t_0}}\,z_0,
\qquad h_*=-b(c+t_0)\Delta w_*.
\end{equation}
The multiplier belongs to $C^{2,\gamma}$, so $w_*\in X$ and $h_*\in C^{0,\gamma}$. Also $h_*\ne0$: otherwise $w_*$ would be harmonic with zero boundary trace and hence vanish, contradicting $z_0\ne0$.

For this datum, the unique solution of \eqref{aux} at $t=t_0$ is $w_*$, and the function in \eqref{zt} is $z_0$. Thus
\[
F_{h_*}(t_0)-t_0F_{h_*}'(t_0)
=\mathcal Q_{t_0}(z_0)=\kappa(t_0)\|z_0\|_2^2<0.
\]
Consequently $R_{h_*}'(t_0)<0$. By continuity of the derivative, choose $0<t_A<t_B$ near $t_0$ with $R_{h_*}(t_A)>R_{h_*}(t_B)>0$. Set
\begin{equation}\label{amplitudeinterval}
s_-:=\sqrt{R_{h_*}(t_B)},\qquad
s_+:=\sqrt{R_{h_*}(t_A)}.
\end{equation}
For $s\in(s_-,s_+)$, the continuous function $R_{h_*}-s^2$ is negative at zero, positive at $t_A$, negative at $t_B$, and positive for sufficiently large $t$. It therefore has a root in each of $(0,t_A)$, $(t_A,t_B)$ and $(t_B,\infty)$. These roots yield three solutions with distinct energies.

The datum must change sign: the one-sign argument following Lemma~\ref{derivative} would otherwise give $R_{h_*}'>0$ everywhere, contradicting $R_{h_*}'(t_0)<0$. Since $h_*$ is continuous, it therefore takes both positive and negative values in $\Om$.

Finally, if uniqueness held for every datum while $\kappa(t_0)<0$ for some $t_0$, any datum $s h_*$ with $s$ in \eqref{amplitudeinterval} would contradict that assertion. This proves the converse implication and the equivalence.
\end{proof}

\begin{remark}\label{quantifiers}
A negative eigenvalue guarantees the existence of suitable sign-changing data with multiplicity. It does not guarantee multiplicity for every datum, or for every amplitude of a fixed datum. The criterion involves only $c=a/b$ and the domain; the coefficient $b$ enters the construction of $h_*$. The theorem is an exact characterization of \emph{uniqueness for all data}, not an explicit solution count for each prescribed $h$.
\end{remark}

A negative quadratic-form value can be detected by a single trial function. The next consequence gives a direct sufficient test for the multiplicity alternative using only the coefficients and the domain.

\begin{corollary}\label{trial}
If, for some $t_0>0$ and $z\in\Hone\setminus\{0\}$,
\[
\int_\Om \frac{t_0^2|\nabla c|^2z^2}{(c+t_0)^2(c+3t_0)^2}\,dx
>\int_\Om|\nabla z|^2\,dx,
\]
then the multiplicity conclusion of Theorem~\ref{main} holds. In particular, it suffices to verify
\[
\int_\Om W_{t_0}e_1^2\,dx>\lambda_1\int_\Om e_1^2\,dx,
\]
where $e_1$ is the first Dirichlet eigenfunction of $-\Delta$.
\end{corollary}
\begin{proof}
The indicated Rayleigh quotient is negative, so $\kappa(t_0)<0$.
\end{proof}

For a source fixed in advance, the relevant test is the quadratic form evaluated along its own auxiliary solutions. This yields an exact criterion for uniqueness at every amplitude and a sufficient criterion for multiplicity at a specified amplitude.

\begin{proposition}\label{fixedh}
Fix $h\ne0$. If $\mathcal Q_{t_0}(z_{t_0})<0$ for some $t_0>0$, there is an open interval of amplitudes $s$ for which the equation with datum $s h$ has at least three solutions. For the particular amplitude $s=1$, it suffices to find $0<t_A<t_B$ such that
\[
F_h(t_A)<t_A,\qquad F_h(t_B)>t_B.
\]
Furthermore, there is exactly one solution for every amplitude $s>0$ if and only if $\mathcal Q_t(z_t)\ge0$ for every $t>0$.
\end{proposition}
\begin{proof}
The first assertion follows from $R_h'(t_0)<0$ and the same three-interval argument as above. For the second, $F_h(t)-t$ is positive at zero, negative at $t_A$, positive at $t_B$, and negative for sufficiently large $t$.
For the equivalence, nonnegative quadratic forms along $z_t$ give strict increase of $R_h$ by analyticity. Conversely, uniqueness for every amplitude means that $R_h$ is injective. A continuous injective function on an interval is strictly monotone; its endpoint behavior forces it to be increasing, and differentiability gives $R_h'\ge0$. Use \eqref{key}.
\end{proof}

\subsection{An explicit coefficient condition}\label{sec:quantitative}

Maximizing the spectral potential with respect to the energy parameter gives a coefficient condition that can be checked without solving an eigenvalue problem. This sufficient condition applies to every source and allows equality at the stated threshold.

\Needspace{9\baselineskip}
\begin{corollary}\label{logcriterion}
If
\begin{equation}\label{logbound}
\|\nabla\log(a/b)\|_\infty
\le(4+2\sqrt3)\sqrt{\lambda_1(\Om)},
\end{equation}
then problem \eqref{P} has exactly one solution for every $h\in C^{0,\gamma}(\overline\Om)$.
\end{corollary}
\begin{proof}
For fixed $c>0$, differentiation of $q(t)=t/[(c+t)(c+3t)]$ gives
\[
q'(t)=\frac{c^2-3t^2}{(c+t)^2(c+3t)^2}.
\]
The maximum occurs at $t=c/\sqrt3$ and equals $1/[(4+2\sqrt3)c]$. Pointwise in $x$, therefore,
\[
W_t(x)\le\frac{|\nabla\log c(x)|^2}{(4+2\sqrt3)^2}\le\lambda_1.
\]
Poincar\'e yields $\mathcal Q_t(z)\ge0$ for every $z\in\Hone$ and every $t>0$. Apply Theorem~\ref{main}. Equality in \eqref{logbound} is allowed because the theorem uses nonnegative, rather than strictly positive, spectra.
\end{proof}

The preceding corollary extends the earlier quantitative condition~\eqref{old-bound}. Indeed, that condition implies
\[
\|\nabla\log c\|_\infty\le\frac{\|\nabla c\|_\infty}{c_L}
\le\frac32\sqrt{\lambda_1}\frac{c_L}{c_M}
\le\frac32\sqrt{\lambda_1},
\]
and hence~\eqref{logbound}. The following example shows that the converse does not hold.

\begin{example}\label{example-uniqueness}
Let $\Om=B_1(0)\subset\R^N$, $N\ge2$, and take
\[
b(x)=1,\qquad a(x)=e^{Kx_1},\qquad K=\sqrt{\lambda_1(\Om)}.
\]
We claim that problem~\eqref{P} has exactly one solution for every source, although the coefficients do not satisfy~\eqref{old-bound}.

In fact, $c=a/b=e^{Kx_1}$ and $\nabla\log c=(K,0,\ldots,0)$. Therefore
\[
\|\nabla\log c\|_\infty=K=\sqrt{\lambda_1},
\]
so Corollary~\ref{logcriterion} applies. On the other hand,
\[
c_L=e^{-K},\qquad c_M=e^K,\qquad
\|\nabla c\|_\infty=Ke^K.
\]
Consequently, the left-hand side of~\eqref{old-bound} is
\[
\frac{Ke^{4K}}{\sqrt{\lambda_1}}=e^{4K}>\frac32.
\]
To justify the last inequality in every dimension, the one-dimensional Poincar\'e inequality on slices gives $\lambda_1(B_1^N)\ge\pi^2/4$, hence $K\ge\pi/2$. Finally,
\[
\Delta c=K^2c<2K^2c=\frac{2|\nabla c|^2}{c}.
\]
Thus the example belongs to the differential regime~\eqref{old-ii-diff}. It shows that~\eqref{logbound} covers coefficients outside the earlier sufficient condition; it does not establish optimality of its constant.
\end{example}

\section{The number of solutions for a fixed source}\label{sec:counts}

Fix $h\ne0$ and write $F=F_h$, $R=R_h$. A turning point means a strict local maximum or minimum of $R$. Stationary points without a change of monotonicity remain relevant to linearized invertibility, but do not create endpoints in the counting formula.

\subsection{Uniqueness at small and large amplitudes}\label{sec:regimes}
Endpoint estimates provide the control needed for finiteness of the solution count.
\begin{theorem}\label{amplitudes}
For arbitrary fixed positive $a,b$ satisfying the hypotheses and any fixed $h\ne0$, there is exactly one solution with datum $s h$ for all sufficiently small $s>0$, and also for all sufficiently large $s>0$.
\end{theorem}
\begin{proof}
For small amplitudes, put $K=\|g\|_2^2/(\lambda_1c_L^2)$. Equation \eqref{Fbound} shows that every root lies in $[0,s^2K]$ and that $t\mapsto s^2F_h(t)$ maps this interval into itself. Formula \eqref{Fprimebound} shows that it is a contraction if
\begin{equation}\label{smalls}
\frac{2s^2\|g\|_2^2}{\lambda_1c_L^3}<1.
\end{equation}
Banach's theorem gives exactly one root.

For large amplitudes, we first show that the auxiliary energy eventually decreases. Let $v=A^{-1}g\ne0$. Since $c$ is bounded,
\[
\frac{tg}{c+t}\to g,\qquad -\frac{t^2g}{(c+t)^2}\to-g
\quad\text{in }L^2(\Om).
\]
Equations \eqref{aux} and \eqref{wprime} therefore give
\[
tw_t\to v,\qquad t^2\dot w_t\to-v\quad\text{in }\Hone.
\]
Continuity of the $H_0^1$ inner product now gives
\begin{equation}\label{asymptotic}
t^2F_h(t)\to\|\nabla v\|_2^2>0,\qquad
t^3F_h'(t)\to-2\|\nabla v\|_2^2<0.
\end{equation}
Choose $T>0$ such that $F_h'(t)<0$ for $t\ge T$, and let $m=\min_{[0,T]}F_h>0$. If $s^2m>T$, then $s^2F_h(t)-t>0$ on $[0,T]$. On $[T,\infty)$ this function is strictly decreasing, since its derivative is $s^2F_h'(t)-1<0$, and it tends to $-\infty$. Hence it has exactly one root.
\end{proof}

\subsection{Finiteness and the counting formula}
Analyticity rules out accumulation in a compact energy interval; the endpoint estimates prevent critical points from escaping to zero or infinity.
\begin{lemma}\label{finite}
For every fixed $h\ne0$, $R'(0)=1/F(0)>0$, and, with
\[
K_h=\int_\Om |\nabla A^{-1}(h/b)|^2\,dx>0,
\]
one has
\begin{equation}\label{Rasymptotic}
\lim_{t\to\infty}\frac{R(t)}{t^3}=\frac1{K_h},\qquad \lim_{t\to\infty}\frac{R'(t)}{t^2}=\frac3{K_h}.
\end{equation}
The set $\{t>0:R'(t)=0\}$ is finite. For every $s>0$, the equation $R(t)=s^2$ has finitely many roots, all positive. The strict local extrema can be listed as
\begin{equation}\label{extrema-order}
0<\alpha_1<\beta_1<\cdots<\alpha_k<\beta_k,
\end{equation}
where each $\alpha_j$ is a maximum and $\beta_j$ is the following minimum. The case $k=0$ is allowed. The curve is strictly decreasing on each $[\alpha_j,\beta_j]$ and strictly increasing on each intervening interval, including the initial and final intervals. These intervals can contain stationary points without a change of monotonicity.
\end{lemma}
\begin{proof}
The derivative at zero follows from $R=t/F$, $F(0)>0$, and analyticity near zero. Let $v=A^{-1}(h/b)$. Formula~\eqref{asymptotic} gives
\[
t^2F(t)\to K_h,\qquad t^3F'(t)\to-2K_h.
\]
Since $R'=(F-tF')/F^2$, we obtain
\[
t^2(F-tF')\to3K_h,\qquad t^4F^2\to K_h^2,
\]
which proves~\eqref{Rasymptotic}. Thus $R'>0$ near zero and for all sufficiently large $t$.

All zeros of $R'$ lie in a compact subinterval of $(0,\infty)$. If there were infinitely many, an accumulation point and the identity theorem for real analytic functions would force $R'$ to vanish identically on $(0,\infty)$, contradicting its positivity near zero. Hence there are only finitely many critical points.

Fix $s>0$. By $R(0)=0$ and $R(t)\to\infty$, all roots of $R-s^2$ lie in a compact subinterval of $(0,\infty)$. Infinitely many roots would again force constancy by analyticity, a contradiction. At least one root exists by Lemma~\ref{reduction}.

At each isolated zero of $R'$, the derivative either changes sign or retains its sign. A change from positive to negative produces a strict local maximum; a change from negative to positive produces a strict local minimum. Since the initial and final signs are positive, these changes alternate and occur in an even number. They give precisely~\eqref{extrema-order}. On every interval between consecutive extrema the derivative has a fixed sign except at finitely many zeros. Integrating the derivative between two distinct points proves strict monotonicity on that interval. This also proves $R(\beta_j)<R(\alpha_j)$.
\end{proof}

\begin{proof}[Proof of Theorem~\ref{count}]
Fix $s>0$ and set $y=s^2$. By Lemmas~\ref{reduction} and~\ref{finite}, it suffices to count the finitely many positive roots of $R-y$.

Every root is either a crossing or a tangency. To justify this classification even at a degenerate critical point, let $t_*$ be a root. Analyticity and nonconstancy yield a finite integer $m\ge1$ and $a_m\ne0$ such that
\[
\lim_{t\to t_*}\frac{R(t)-y}{(t-t_*)^m}=a_m.
\]
If $m$ is odd, the sign changes and the root is a crossing, upward when $a_m>0$ and downward when $a_m<0$. If $m$ is even, the sign does not change and $t_*$ is a strict local extremum. This root is a tangency. In particular, a stationary point that is not an extremum remains a crossing and is counted once.

Let $p$ and $q$ denote the numbers of upward and downward crossings, respectively, and let $e$ be the number of tangencies. The function $R-y$ is negative near zero and positive for large $t$. Across its ordered roots, tangencies do not change the sign; upward crossings change it from negative to positive, and downward crossings do the reverse. Therefore
\begin{equation}\label{crossing-balance}
p-q=1.
\end{equation}

On each strictly decreasing interval $(\alpha_j,\beta_j)$, there is exactly one downward crossing if $R(\beta_j)<y<R(\alpha_j)$ and none otherwise. Every downward crossing belongs to one of these intervals: at a stationary point which is not an extremum, analyticity gives an odd-order zero of $R-y$, and strict decrease on the interval still makes it a downward crossing. Thus $q=D_h(s)$, including crossings with vanishing derivative. A tangency occurs exactly when a local extremum has value $y$, so $e=E_h(s)$; extrema at the same level are different roots and are counted separately. Using~\eqref{crossing-balance}, the total is
\[
p+q+e=1+2q+e=1+2D_h(s)+E_h(s),
\]
which proves~\eqref{exact-count}.

For each $j$, its contribution to $2D_h+E_h$ is either $0$, $1$, or $2$, because $s_j^-<s_j^+$. This proves the upper bound. Away from the finite set of extremal amplitudes, $E_h=0$ and the membership conditions defining $D_h$ are unchanged on each connected component. The assertions about constancy and parity follow.
\end{proof}

The full set of amplitudes admitting multiple solutions follows directly from the counting formula, including its extremal levels. Two intervals may overlap or meet at an endpoint; the formula counts the corresponding extrema separately before their intervals are merged into connected components.

\begin{corollary}\label{nonunique-set}
For a fixed $h\ne0$, define
\[
\mathcal M_h:=\{s>0:N_h(s)\ge2\}.
\]
Then
\begin{equation}\label{Mset}
\mathcal M_h=\bigcup_{j=1}^k[s_j^-,s_j^+].
\end{equation}
If nonempty, this set is compact in $(0,\infty)$ and has finitely many connected components, each a closed interval of positive length. At every point $s_c$ of its boundary relative to $(0,\infty)$,
\begin{equation}\label{boundary-count}
N_h(s_c)=1+E_h(s_c)\ge2.
\end{equation}
In particular, there are exactly two solutions at such a boundary point if and only if exactly one local extremum of $R_h$ has value $s_c^2$.
Moreover,
\[
\{s>0:N_h(s)\ge3\}
=\bigcup_{j=1}^k(s_j^-,s_j^+)
\;\cup\;\{s>0:E_h(s)\ge2\}.
\]
\end{corollary}
\begin{proof}
Formula~\eqref{exact-count} gives $N_h(s)\ge2$ precisely when at least one interval in~\eqref{Mset} contains $s$. Each interval has positive length, and there are finitely many; their union is bounded and separated from zero. A connected component is a union of one or more overlapping or touching closed intervals, hence is a closed interval of positive length.

If $s_c\in\partial\mathcal M_h$, it cannot lie strictly between the endpoints of any interval, since that would give a neighborhood contained in $\mathcal M_h$. Hence $D_h(s_c)=0$. Closedness gives $s_c\in\mathcal M_h$, so $E_h(s_c)\ge1$ and~\eqref{boundary-count} follows. The characterization of exactly two solutions is immediate. Finally, $N_h(s)\ge3$ is equivalent to $D_h(s)\ge1$ or $E_h(s)\ge2$, which proves the last assertion.
\end{proof}

When the curve has only one maximum and one minimum, the endpoints and the interior count are completely determined. This condition concerns the turning points only; additional stationary points without a change of monotonicity are permitted.

\begin{corollary}\label{single-pair}
Suppose $R_h$ has exactly one strict local maximum $\alpha$ and one strict local minimum $\beta$. Put $s_-:=\sqrt{R_h(\beta)}$ and $s_+:=\sqrt{R_h(\alpha)}$. Then $0<s_-<s_+$ and
\[
N_h(s)=
\begin{cases}
1,&0<s<s_-\text{ or }s>s_+,\\
2,&s=s_-\text{ or }s=s_+,\\
3,&s_-<s<s_+.
\end{cases}
\]
Thus $[s_-,s_+]$ is exactly the nonuniqueness set, and its endpoints each have exactly two distinct solutions, without a nondegeneracy assumption.
\end{corollary}
\begin{proof}
Apply~\eqref{exact-count} with $k=1$. In the interior, $D_h=1$ and $E_h=0$; at either endpoint, $D_h=0$ and $E_h=1$; outside, both are zero.
\end{proof}

\begin{figure}[tbp]
\centering
\resizebox{\linewidth}{!}{%
\begin{tikzpicture}[font=\sffamily\small,>=Latex]
\node[anchor=west,font=\bfseries\large,text=navy] at (0,6.9) {Exact solution counts from intersections};
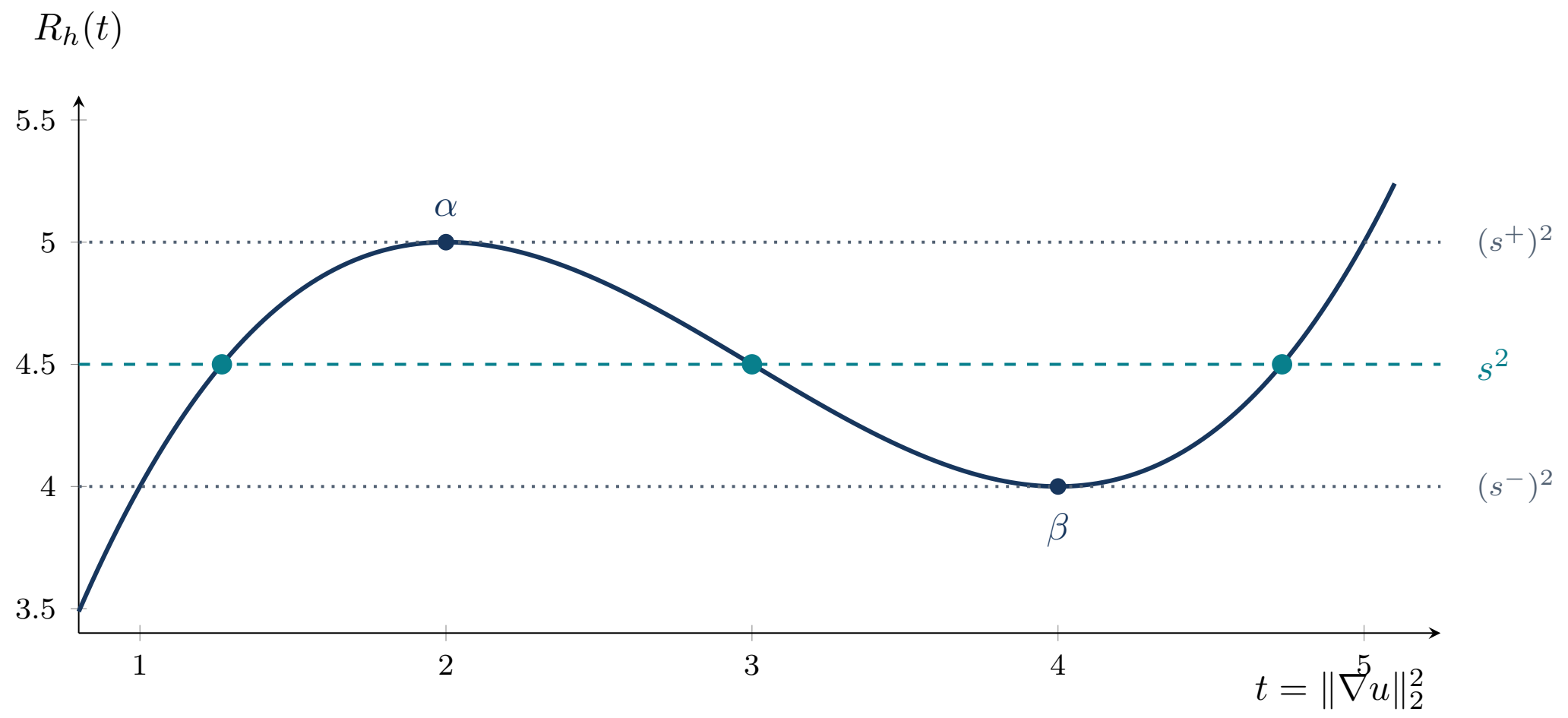
\begin{axis}[at={(0,0)},anchor=south west,width=14.3cm,height=6.6cm,xmin=0.8,xmax=5.25,ymin=3.4,ymax=5.6,axis lines=left,xtick={1,2,3,4,5},ytick={3.5,4,4.5,5,5.5},tick label style={font=\scriptsize},xlabel={$t=\|\nabla u\|_2^2$},ylabel={$R_h(t)$},xlabel style={at={(axis description cs:1,-.04)},anchor=north east},ylabel style={at={(axis description cs:0,1.06)},anchor=south,rotate=-90},clip=false]
\addplot[navy,very thick,domain=0.8:5.1,samples=200,restrict y to domain=3.4:5.6]{.25*x^3-2.25*x^2+6*x};
\addplot[teal,dashed,thick,domain=0.8:5.25]{4.5};
\addplot[slate,dotted,thick,domain=0.8:5.25]{5};
\addplot[slate,dotted,thick,domain=0.8:5.25]{4};
\addplot[only marks,mark=*,mark size=2.5pt,teal] coordinates {(1.267949,4.5) (3,4.5) (4.732051,4.5)};
\addplot[only marks,mark=*,mark size=2pt,navy] coordinates {(2,5) (4,4)};
\node[above,text=navy] at (axis cs:2,5.05) {$\alpha$};
\node[below,text=navy] at (axis cs:4,3.95) {$\beta$};
\node[anchor=west,text=teal] at (axis cs:5.32,4.5) {$s^2$};
\node[anchor=west,text=slate,font=\scriptsize] at (axis cs:5.32,5) {$(s^+)^2$};
\node[anchor=west,text=slate,font=\scriptsize] at (axis cs:5.32,4) {$(s^-)^2$};
\end{axis}
\node[anchor=west,text=slate,font=\scriptsize] at (0,-1.05) {One maximum--minimum pair: $N_h(s)=1,2,3,2,1$ across increasing amplitudes; the three dots indicate distinct energies.};
\node[anchor=west,text=slate,font=\scriptsize] at (0,-1.47) {Illustrative scalar curve, not numerical data for the coefficients in Theorem A.};
\end{tikzpicture}
}
\caption{Schematic scalar reduction and exact solution counts under the single-pair hypothesis of Corollary~\ref{single-pair}. Horizontal levels represent squared source amplitudes. The three marked intersections at an intermediate level correspond to distinct Dirichlet energies; the extremal levels have two intersections each. The curve is illustrative and is not computed from the coefficients constructed in Theorem~\ref{realization-three}.}
\label{fig:energy-curves}
\end{figure}

Figure~\ref{fig:energy-curves} contrasts the monotone geometry with the conditional single-pair geometry of Corollary~\ref{single-pair}.

\subsection{Behavior of the solutions for small and large parameters}

Theorem~\ref{amplitudes} gives uniqueness when $s$ is sufficiently small or sufficiently large. We now describe the corresponding solutions in the classical norm. The following estimates also specify the error in each approximation. Throughout the proof, $C$ denotes a positive constant independent of $s$ and $t$, whose value may change from one inequality to another.

\begin{corollary}\label{profiles}
Fix $h\ne0$, put $g=h/b$, and let $u_s$ be the unique solution with source $s h$ in the ranges given by Theorem~\ref{amplitudes}. Set
\[
t_s=\|\nabla u_s\|_2^2,\qquad F_0=F_h(0),\qquad
v=A^{-1}g,\qquad K_h=\|\nabla v\|_2^2.
\]
Then $F_0,K_h>0$, and there are constants $C>0$ and $0<s_0<s_1$ such that:
\begin{enumerate}
\item For every $0<s<s_0$,
\begin{align}
|t_s-F_0s^2|&\le Cs^4,\label{small-energy-profile}\\
\|u_s-s w_0-F_0s^3\dot w_0\|_X&\le Cs^5.\label{small-solution-profile}
\end{align}
\item For every $s>s_1$,
\begin{align}
|t_s-K_h^{1/3}s^{2/3}|&\le C,\label{large-energy-profile}\\
\|u_s-K_h^{-1/3}s^{1/3}v\|_X&\le Cs^{-1/3}.\label{large-solution-profile}
\end{align}
\end{enumerate}
In particular,
\[
\lim_{s\downarrow0}\left\|\frac{u_s}{s}-w_0\right\|_X=0,
\qquad
\lim_{s\to\infty}\left\|\frac{u_s}{s^{1/3}}-K_h^{-1/3}v\right\|_X=0.
\]
\end{corollary}
\begin{proof}
We first consider small values of $s$. The proof of Theorem~\ref{amplitudes} gives $0<t_s\le Cs^2$. Since $F_h$ and $w_t$ are analytic near zero, Taylor's theorem gives
\[
|F_h(t)-F_0|\le Ct,\qquad
\|w_t-w_0-t\dot w_0\|_X\le Ct^2
\]
for all sufficiently small $t\ge0$. Consequently,
\[
|t_s-F_0s^2|=s^2|F_h(t_s)-F_0|\le Cs^2t_s\le Cs^4.
\]
Using $u_s=s w_{t_s}$, we also obtain
\[
\|u_s-s w_0-F_0s^3\dot w_0\|_X
\le Cs t_s^2+s|t_s-F_0s^2|\,\|\dot w_0\|_X
\le Cs^5.
\]
This proves the first assertion.

We next consider large values of $s$. First, $t_s\to\infty$. Otherwise, along a sequence $s\to\infty$, the energies would remain in a compact interval where $F_h$ has a positive minimum, contradicting $t_s=s^2F_h(t_s)$.
Since $c$ is fixed, $(1+c/t)^{-1}$ is uniformly bounded in $C^{0,\gamma}(\overline\Om)$ for large $t$. The identity
\[
\frac{g}{c+t}-\frac gt=-\frac{gc}{t^2(1+c/t)}
\]
and the Schauder estimate therefore give
\begin{equation}\label{strong-w-expansion}
\left\|w_t-\frac vt\right\|_X\le\frac C{t^2},\qquad
\left|F_h(t)-\frac{K_h}{t^2}\right|\le\frac C{t^3}.
\end{equation}
For the second inequality, expand the squared gradient norm and use the first one. Substituting $t=t_s$ and recalling the energy equation, we get
\[
\left|\frac{t_s^3}{s^2}-K_h\right|\le\frac C{t_s}.
\]
Thus, if $T_s=K_h^{1/3}s^{2/3}$, then $t_s/T_s\to1$. In particular, $t_s$ and $T_s$ are bounded above and below by positive constant multiples of each other for large $s$. Factoring the difference of cubes yields
\[
|t_s-T_s|
\le\frac{Cs^2}{t_s(t_s^2+t_sT_s+T_s^2)}\le C,
\]
which proves~\eqref{large-energy-profile}. Finally,
\[
\left\|u_s-\frac{s}{t_s}v\right\|_X\le\frac{Cs}{t_s^2},
\qquad
\left|\frac{s}{t_s}-\frac{s}{T_s}\right|
\le\frac{Cs}{t_sT_s}.
\]
Both right-hand sides are bounded by $Cs^{-1/3}$. Since $s/T_s=K_h^{-1/3}s^{1/3}$, this proves~\eqref{large-solution-profile}. Dividing the solution estimates by $s$ and $s^{1/3}$, respectively, gives the stated limits.
\end{proof}

\section{The linearized equation and turning points}\label{sec:linearization}

\subsection{Singular points of the solution curve}
The scalar derivative detects every singular linearization, including singularities at stationary points without a change in the solution count. Equip $Y=C^{0,\gamma}(\overline\Om)$ with its usual norm, and call a solution nondegenerate when the derivative with respect to $u$ of the original equation is a bounded isomorphism from $X$ onto $Y$. The reason a single scalar derivative suffices is that the nonlocal part of the linearization has rank one; the proof below exhibits this reduction and solves it explicitly.

For a solution $u=s w_t$, let $\mathcal L_{u,s}:X\to Y$ denote the linearized operator
\begin{equation}\label{original-linearization}
\mathcal L_{u,s}v=-b(c+t)\Delta v
-2b\Delta u\int_\Om\nabla u\cdot\nabla v\,dx.
\end{equation}

\Needspace{17\baselineskip}
\begin{proposition}\label{linearization}
Fix $h\ne0$. Then the following assertions hold.
\begin{enumerate}
\item All solutions with a positive parameter are parametrized by
\begin{equation}\label{solution-curve}
s(t)=\sqrt{R_h(t)},\qquad u(t)=s(t)w_t,\qquad t>0.
\end{equation}
This is a regular analytic curve. The parametrization is injective, and its inverse is the continuous energy map $\mathcal E(u)=\|\nabla u\|_2^2$. Moreover, $\mathcal E'(u(t))u'(t)=1$.
\item The operator $\mathcal L_{u,s}$ is Fredholm of index zero. It is invertible if and only if $R_h'(t)\ne0$.
\item If $R_h'(t)=0$, its kernel is generated by $\dot w_t$, and its range has codimension one. Thus both the kernel and the cokernel have dimension one, including at degenerate stationary points.
\item Near every nondegenerate solution, the solutions form a unique analytic graph over the parameter $s$.
\end{enumerate}
\end{proposition}
\begin{proof}
Lemma~\ref{reduction} gives the complete analytic parametrization~\eqref{solution-curve} and $\mathcal E(u(t))=t$. The energy is continuous on $X$, so it gives the continuous inverse and proves injectivity. Differentiating the energy identity yields $\mathcal E'(u(t))u'(t)=1$; hence $u'(t)\ne0$ and the curve is regular everywhere, including at stationary amplitudes.

Consider the analytic map
\[
\mathcal G(u,s)=-b(c+\mathcal E(u))\Delta u-s h\in Y.
\]
Its derivative in $u$ is~\eqref{original-linearization}. To compute the inverse and the range explicitly, define
\[
B_t f=A^{-1}\!\left(\frac{f}{b(c+t)}\right),\qquad
\ell_{u,s}(v)=2s\int_\Om\nabla u\cdot\nabla v\,dx.
\]
Multiplication by $b(c+t)$ and the Schauder isomorphism show that $B_t:Y\to X$ is a bounded isomorphism. For clarity, put $J(v)=\int_\Om\nabla u\cdot\nabla v\,dx$ in this calculation. Since $-\Delta u=s g/(c+t)$ and $A^{-1}(g/(c+t)^2)=-\dot w_t$, we obtain
\[
B_t\mathcal L_{u,s}v
=v+A^{-1}\!\left(\frac{2s g}{(c+t)^2}\right)J(v)
=v-2s\dot w_t J(v).
\]
Recalling $\ell_{u,s}(v)=2sJ(v)$ gives
\begin{equation}\label{rank-one-reduction}
B_t\mathcal L_{u,s}v
=v-\dot w_t\,\ell_{u,s}(v).
\end{equation}
The right-hand side is the identity minus an operator of rank one. Moreover,
\[
\ell_{u,s}(\dot w_t)
=2s^2\int_\Om\nabla w_t\cdot\nabla\dot w_t\,dx
=s^2F_h'(t).
\]
Using $t=s^2F_h(t)$ in the formula for $R_h'$, we obtain
\begin{equation}\label{linearization-factor}
d(t):=1-s^2F_h'(t)=F_h(t)R_h'(t).
\end{equation}

In particular, solving $\mathcal L_{u,s}v=f$ is equivalent to
$v-\dot w_t\ell_{u,s}(v)=B_tf$. Applying $\ell_{u,s}$ gives
$d(t)\ell_{u,s}(v)=\ell_{u,s}(B_tf)$.
This scalar compatibility equation explains both the inverse formula when $d(t)\ne0$ and the range restriction when $d(t)=0$.

If $d(t)\ne0$, multiplication verifies that the inverse of $v\mapsto v-\dot w_t\ell_{u,s}(v)$ is
\[
y\longmapsto y+\frac{\dot w_t}{d(t)}\ell_{u,s}(y),
\]
and hence the inverse is given by
\begin{equation}\label{linearization-inverse}
\mathcal L_{u,s}^{-1}f=B_t f+\frac{\dot w_t}{d(t)}\ell_{u,s}(B_t f).
\end{equation} If $d(t)=0$, then $\ell_{u,s}(\dot w_t)=1$. In particular, both $\ell_{u,s}$ and $\dot w_t$ are nonzero. Formula~\eqref{rank-one-reduction} then has kernel $\operatorname{span}\{\dot w_t\}$ and range $\ker\ell_{u,s}$: the range inclusion follows by applying $\ell_{u,s}$, and every $y\in\ker\ell_{u,s}$ is its own preimage. Transporting the range through $B_t$, we obtain
\begin{equation}\label{singular-kernel-range}
\ker\mathcal L_{u,s}=\operatorname{span}\{\dot w_t\},\qquad
\operatorname{Ran}\mathcal L_{u,s}=\{f\in Y:\ell_{u,s}(B_t f)=0\}.
\end{equation} These formulas also prove the Fredholm assertion in both cases. Finally, the analytic implicit function theorem applied to $\mathcal G$ gives the asserted local graph whenever $\mathcal L_{u,s}$ is invertible.
\end{proof}

The same singular points can be described using the equivalent equation $\mathcal P(u,s)=u-s w_{\mathcal E(u)}=0$ in $X$. At a solution, $D_u\mathcal P=I-\dot w_t\ell_{u,s}$. At every singular point,
\begin{equation}\label{amplitude-transversality}
\ell_{u,s}(D_s\mathcal P)
=\ell_{u,s}(-w_t)=-2s^2F_h(t)=-2t\ne0.
\end{equation}
Thus the amplitude direction is outside the range of $D_u\mathcal P$, regardless of the order of the stationary point. This transversality does not by itself imply a fold; for that, the nonzero second derivative in the next proposition is needed.

\subsection{Nondegenerate turning points}
We now consider a strict extremum at which $R_h''$ does not vanish. Near such a point, two solutions meet at the same parameter value. The following result describes on which side they exist and how their energies approach the critical energy.

\begin{proposition}\label{fold}
Fix $h\ne0$ and suppose $t_c>0$ satisfies
\[
R_h'(t_c)=0,\qquad R_h''(t_c)\ne0.
\]
Set $s_c=\sqrt{R_h(t_c)}$ and $u_c=s_c w_{t_c}$. The curve~\eqref{solution-curve} has a nondegenerate turning point in its amplitude coordinate at $(u_c,s_c)$. For $s$ close to $s_c$ on the side
\[
(s-s_c)R_h''(t_c)>0,
\]
there are exactly two nearby solutions, whose energies satisfy
\begin{equation}\label{energy-fold}
\lim_{\substack{s\to s_c\\(s-s_c)R_h''(t_c)>0}}
\frac{t_\pm(s)-t_c}{\sqrt{|s-s_c|}}=\pm C_c,\qquad C_c=\sqrt{\frac{4s_c}{|R_h''(t_c)|}}.
\end{equation}
The corresponding solutions satisfy
\begin{equation}\label{solution-fold}
\lim_{\substack{s\to s_c\\(s-s_c)R_h''(t_c)>0}}
\left\|\frac{u_\pm(s)-u_c}{\sqrt{|s-s_c|}}
\mp s_c C_c\dot w_{t_c}\right\|_X=0.
\end{equation}
On the opposite side there is no nearby solution, and at $s=s_c$ there is exactly one nearby solution. These assertions are local; other solutions can exist away from $u_c$.
\end{proposition}
\begin{proof}
Proposition~\ref{linearization} gives the complete regular analytic curve and its continuous energy inverse. Differentiating $s(t)^2=R_h(t)$ gives
\[
s'(t_c)=0,\qquad s''(t_c)=\frac{R_h''(t_c)}{2s_c}\ne0.
\]
Moreover $u'(t_c)=s_c\dot w_{t_c}\ne0$. Indeed the right-hand side of~\eqref{wprime} is not identically zero, so $\dot w_{t_c}\ne0$. This proves regularity of the curve and nondegeneracy of the amplitude turning point.

Taylor's theorem yields
\[
\lim_{t\to t_c}\frac{s(t)-s_c}{(t-t_c)^2}
=\frac{R_h''(t_c)}{4s_c}.
\]
Choose a sufficiently small energy neighborhood so that $s'(t)$ has opposite nonzero signs on its two sides. The restrictions of $s(t)$ to those sides are strictly monotone. Their ranges contain a common one-sided neighborhood of $s_c$, giving exactly two local inverses on the indicated side and none on the other. The preceding limit gives~\eqref{energy-fold}. Moreover, differentiability of $u(t)$ in $X$ gives
\[
\lim_{t\to t_c}\left\|\frac{u(t)-u_c}{t-t_c}-s_c\dot w_{t_c}\right\|_X=0.
\]
Combining this limit with~\eqref{energy-fold} proves~\eqref{solution-fold}. Continuity of the energy functional ensures that a solution sufficiently close to $u_c$ has energy in this neighborhood, so no other nearby solutions are missed.

The singular kernel and the transversality of the amplitude direction follow from Proposition~\ref{linearization} and~\eqref{amplitude-transversality}. The local description above uses the complete scalar parametrization, so no additional nearby branches are omitted.
\end{proof}

\section{A construction with exactly three solutions}\label{sec:ball}

In this section, we prove Theorem~\ref{realization-three}. We shall work on the unit ball and construct the coefficients together with the source. The first part of the argument gives two solutions explicitly and a third one by continuity. We then prove that these are the only solutions. This last step is necessary because the existence of three solutions alone does not determine their exact number.

\subsection{Oscillatory coefficients and prescribed energies}
We begin with a lemma that gives at least three solutions. Its proof explains how the coefficients are chosen so that two auxiliary linear solutions solve the same nonlocal problem. The exact count will be established in the next subsection. The symbols $\mu_k,\nu_k$ below denote two prescribed solution energies, not extrema of $R_h$. In particular, they are unrelated to the maximum--minimum labels $\alpha_j,\beta_j$ in Theorem~\ref{count}.
\begin{lemma}\label{ball}
Let $\Om=B_1(0)\subset\R^N$, $N\ge2$. For every $L>3/2$, there exist smooth positive coefficients $a,b$ on $\overline\Om$ and a smooth sign-changing datum $h$ such that \eqref{P} has at least three distinct classical solutions, with distinct energies, while
\begin{equation}\label{ballviol}
\frac{\|\nabla(a/b)\|_\infty (a/b)_M}
{\sqrt{\lambda_1}(a/b)_L^2}>L.
\end{equation}
The coefficients also satisfy \eqref{old-ii-diff}.
\end{lemma}
\begin{proof}
\emph{Step 1: oscillating auxiliary data.}
The aim is to find data $f_k$ and multipliers $r_k$ for which $A^{-1}f_k$ has energy tending to zero but $A^{-1}(r_kf_k)$ has a positive limiting energy. Multiplication can retain a nonzero mean even when $f_k$ itself oscillates with zero mean. This is the reason for the following choice.
Choose $\varphi\in C_c^\infty(\Om)$ with $\varphi\ge0$ and $\varphi\not\equiv0$. For positive integers $k$, set
\begin{equation}\label{fk}
f_k=\varphi\sin(kx_1),\qquad
r_k=\frac12+\frac14\sin(kx_1).
\end{equation}
Then $1/4\le r_k\le3/4$. Let
\[
u_k=A^{-1}f_k,\qquad v_k=A^{-1}(r_k f_k),\qquad
\mu_k=\|\nabla u_k\|_2^2,\quad\nu_k=\|\nabla v_k\|_2^2.
\]
Both energies are positive for large $k$.

We record the convergence of the oscillating terms explicitly. For $\eta\in\Hone$, integration by parts, using compact support of $\varphi$, gives
\[
\int_\Om\varphi\sin(kx_1)\eta\,dx
=\frac1k\int_\Om\cos(kx_1)\partial_{x_1}(\varphi\eta)\,dx.
\]
By Cauchy--Schwarz and Poincar\'e, its absolute value is at most $Ck^{-1}\|\nabla\eta\|_2$, with $C$ independent of $k$ and $\eta$. The same estimate holds for $\varphi\cos(kx_1)$. Therefore these functions tend to zero in $H^{-1}(\Om)$.
Since
\begin{equation}\label{rf}
r_k f_k=\frac12\varphi\sin(kx_1)+\frac18\varphi-
\frac18\varphi\cos(2kx_1),
\end{equation}
boundedness of $A^{-1}$ implies
\begin{equation}\label{energylimits}
u_k\to0,\qquad v_k\to v_*:=A^{-1}(\varphi/8)\quad\text{in }\Hone,
\qquad\mu_k\to0,\quad\nu_k\to\nu_*:=\|\nabla v_*\|_2^2>0.
\end{equation}
In particular, $\nu_k>4\mu_k$ for large $k$.

\emph{Step 2: coefficients and two prescribed solutions.}
We want $u_k$ and $v_k$ to solve the same nonlocal equation with their own energies $\mu_k$ and $\nu_k$. Since $-\Delta u_k=f_k$ and $-\Delta v_k=r_kf_k$, it is enough to impose
\[
c_k+\mu_k=r_k(c_k+\nu_k).
\]
Solving this identity for $c_k$ determines the coefficient. For such $k$, define
\begin{equation}\label{ck}
b_k=1,\qquad a_k=c_k:=\frac{\nu_k r_k-\mu_k}{1-r_k},\qquad
h_k=(c_k+\mu_k)f_k.
\end{equation}
All functions are smooth, and $c_k>0$ because $\nu_k r_k-\mu_k\ge\nu_k/4-\mu_k>0$. The datum $h_k$ changes sign: $\varphi$ is strictly positive on some open ball, and, for large $k$, $\sin(kx_1)$ assumes both signs there.
The exact identity
\begin{equation}\label{cidentity}
c_k+\mu_k=r_k(c_k+\nu_k)
\end{equation}
shows that
\[
-(c_k+\mu_k)\Delta u_k=h_k,
\qquad -(c_k+\nu_k)\Delta v_k=h_k.
\]
Thus both are solutions with their own Dirichlet energies.

\emph{Step 3: a third solution.}
Use $w_{k,t}=A^{-1}(h_k/(c_k+t))$ and $F_k(t)=\|\nabla w_{k,t}\|_2^2$ for the auxiliary solution and energy associated with $(c_k,1,h_k)$. Put $G_k(t)=F_k(t)-t$. Here the amplitude is fixed at $s=1$, so Lemma~\ref{reduction} identifies solutions exactly with positive zeros of $G_k$. This scalar function is convenient for the construction; its sign is opposite to that of $R_{h_k}(t)-1$. Step 2 gives
\[
G_k(\mu_k)=G_k(\nu_k)=0.
\]
We prove that both zeros are downward crossings for all large $k$.
By \eqref{energylimits} and \eqref{ck}, $c_k$ is uniformly bounded and separated from zero for large $k$. Indeed, $\mu_k\le\nu_k/8$ eventually and $1/4\le r_k\le3/4$, so
\[
\frac{\nu_k}{6}\le c_k(x)\le3\nu_k,
\]
while $\nu_k\to\nu_*>0$. Thus $h_k=(c_k+\mu_k)f_k$ is uniformly bounded in $L^2$. Formula~\eqref{wprime}, applied to this family, gives a uniform bound for $\dot w_{k,\mu_k}$ in $\Hone$. Since $w_{k,\mu_k}=u_k\to0$,
\[
F_k'(\mu_k)=2\int_\Om\nabla u_k\cdot\nabla\dot w_{k,\mu_k}\,dx\to0.
\]
At $t=\nu_k$, \eqref{cidentity} gives
\[
-\Delta\dot w_{k,\nu_k}
=-\frac{r_k(1-r_k)f_k}{\nu_k-\mu_k}.
\]
The elementary trigonometric identity
\begin{equation}\label{trig}
r_k(1-r_k)f_k=\frac{\varphi}{64}
\bigl(13\sin(kx_1)+\sin(3kx_1)\bigr)
\end{equation}
shows that this right-hand side tends to zero in $H^{-1}(\Om)$, because $\nu_k-\mu_k\to\nu_*>0$. Consequently $\dot w_{k,\nu_k}\to0$ in $\Hone$, and $F_k'(\nu_k)\to0$.
For large $k$, therefore,
\[
G_k'(\mu_k)<0,\qquad G_k'(\nu_k)<0.
\]
There are points $t_A,t_B$ with $\mu_k<t_A<t_B<\nu_k$ for which $G_k(t_A)<0<G_k(t_B)$. The intermediate value theorem gives a third zero $\tau_k\in(t_A,t_B)$. Lemma~\ref{reduction} gives three distinct solutions, whose energies are $\mu_k<\tau_k<\nu_k$.

\emph{Step 4: violation of the earlier bound.}
For all sufficiently large $k$, the ball contains interior points with $\sin(kx_1)=1,-1,0$. The map $r\mapsto(\nu_k r-\mu_k)/(1-r)$ has positive derivative $(\nu_k-\mu_k)/(1-r)^2$. Hence
\[
(c_k)_L=\frac{\nu_k-4\mu_k}{3},\qquad
(c_k)_M=3\nu_k-4\mu_k.
\]
At a point with $x_1=0$, $|\nabla c_k|=k(\nu_k-\mu_k)$. It follows that
\begin{equation}\label{divergingratio}
\frac{\|\nabla c_k\|_\infty(c_k)_M}{\sqrt{\lambda_1}(c_k)_L^2}
\ge\frac{9k(\nu_k-\mu_k)(3\nu_k-4\mu_k)}
{\sqrt{\lambda_1}(\nu_k-4\mu_k)^2}\longrightarrow\infty.
\end{equation}
At an interior point with $\sin(kx_1)=1$, direct differentiation yields
\[
\nabla c_k=0,\qquad\Delta c_k=-4k^2(\nu_k-\mu_k)<0.
\]
For this calculation, $c_k$ depends only on $x_1$ and
$\partial_{x_1}c_k=(\nu_k-\mu_k)\partial_{x_1}r_k/(1-r_k)^2$.
At $\sin(kx_1)=1$, one has $\partial_{x_1}r_k=0$,
$\partial_{x_1}^2r_k=-k^2/4$ and $1-r_k=1/4$, giving the stated Laplacian.
Continuity then gives~\eqref{old-ii-diff} on an open neighborhood. Choose $k$ large enough to satisfy all preceding requirements and~\eqref{ballviol}.
\end{proof}

\subsection{Uniform averaging and the exact count}
\begin{proof}[Proof of Theorem~\ref{realization-three}]
Use the construction in Lemma~\ref{ball}, put $B=\nu_*>0$ and $V=A^{-1}\varphi$, and note that $\|\nabla V\|_2^2=64B$. Write $r(\theta)=1/2+(1/4)\sin\theta$. The right-hand side of the auxiliary equation for $(a_k,b_k,h_k)$ is
\begin{equation}\label{averaging-source}
\frac{h_k(x)}{c_k(x)+t}=\varphi(x)Q_k(t,kx_1),\qquad
Q_k(t,\theta)=\frac{(\nu_k-\mu_k)r(\theta)\sin\theta}
{(\nu_k-t)r(\theta)+t-\mu_k}.
\end{equation}
The coefficients oscillate increasingly rapidly, so no convergence of $w_{k,t}$ in the classical norm $X$ is asserted here. The weaker $H_0^1$ convergence is sufficient because both $F_k$ and $F_k'$ are expressed through that inner product. Each solution for fixed $k$ remains smooth by elliptic regularity.

\emph{Step 1: uniform convergence of the energies and their derivatives.}
Fix $T>0$ and denote the denominator in~\eqref{averaging-source} by $D_k(t,\theta)$. Uniformly in $t\ge0$ and $\theta$, for all sufficiently large $k$,
\[
D_k(t,\theta)=\nu_k r(\theta)-\mu_k+t(1-r(\theta))
\ge\frac{\nu_k}{4}-\mu_k\ge\frac B8>0.
\]
In addition,
\[
\partial_tQ_k(t,\theta)
=-\frac{(\nu_k-\mu_k)r(\theta)(1-r(\theta))\sin\theta}
{D_k(t,\theta)^2}.
\]
Since $\mu_k\to0$ and $\nu_k\to B$, these formulas imply uniform convergence of $Q_k$ and $\partial_tQ_k$ on $[0,T]\times\mathbb R$ to the corresponding functions for
\[
Q(t,\theta)=\frac{r(\theta)\sin\theta}
{r(\theta)+(t/B)(1-r(\theta))}.
\]
Let
\begin{equation}\label{mean-m}
m(y)=\frac1{2\pi}\int_0^{2\pi}
\frac{r(\theta)\sin\theta}{r(\theta)+y(1-r(\theta))}\,d\theta,
\qquad y\ge0.
\end{equation}
The function $Q(t,\theta)-m(t/B)$ has zero mean in $\theta$. Its primitive
\[
P(t,\theta)=\int_0^\theta\bigl(Q(t,\sigma)-m(t/B)\bigr)\,d\sigma
\]\nopagebreak[4]
is periodic. Both $P$ and $\partial_tP$ are uniformly bounded on $[0,T]\times\mathbb R$, because their integrands and parameter derivatives are bounded and have zero mean. Integration by parts gives, for $\eta\in\Hone$,
\[
\int_\Om\varphi(x)\bigl(Q(t,kx_1)-m(t/B)\bigr)\eta(x)\,dx
=-\frac1k\int_\Om P(t,kx_1)\partial_{x_1}(\varphi\eta)\,dx.
\]
Cauchy--Schwarz and Poincar\'e bound this by $C_Tk^{-1}\|\nabla\eta\|_2$, uniformly in $t$. The same argument applies after differentiation in $t$. More explicitly, if $q_{k,t}=\varphi Q_k(t,kx_1)$, smooth dependence on $(\mu_k,\nu_k)$ and the uniform denominator bound give
\[
\sup_{0\le t\le T}\left(
\|q_{k,t}-m(t/B)\varphi\|_{H^{-1}}
+\|\partial_tq_{k,t}-B^{-1}m'(t/B)\varphi\|_{H^{-1}}
\right)
\le C_T\bigl(k^{-1}+\mu_k+|\nu_k-B|\bigr)\to0.
\]
Applying the fixed inverse $A^{-1}:H^{-1}\to\Hone$ proves
\[
w_{k,t}\longrightarrow m(t/B)V
\quad\text{in }C^1([0,T];\Hone).
\]
In particular, $\dot w_{k,t}\to B^{-1}m'(t/B)V$ uniformly in $\Hone$ on $[0,T]$. Using $\|\nabla V\|_2^2=64B$ gives the two explicit limits
\[
F_k(t)\longrightarrow64B\,m(t/B)^2,\qquad
F_k'(t)=2\int_\Om\nabla w_{k,t}\cdot\nabla\dot w_{k,t}\,dx
\longrightarrow128m(t/B)m'(t/B),
\]
both uniformly on $[0,T]$. Consequently,
\begin{equation}\label{limit-energy}
G_k(t):=F_k(t)-t\longrightarrow
G_\infty(t):=64B\,m(t/B)^2-t
\quad\text{in }C^1([0,T]).
\end{equation}

\emph{Step 2: all zeros of the limiting curve.}
Set $D(y)=3+10y+3y^2$. The mean in~\eqref{mean-m} is
\begin{equation}\label{explicit-mean}
m(y)=\frac{4y}{\sqrt{D(y)}\bigl(2+2y+\sqrt{D(y)}\bigr)}.
\end{equation}
Indeed the denominator in the integrand is $A+C\sin\theta$, with $A=(1+y)/2$ and $C=(1-y)/4$. For $y\ne1$, use
\[
\frac{r}{r+y(1-r)}=\frac1{1-y}
\left(1-\frac{y}{A+C\sin\theta}\right),\qquad
\frac1{2\pi}\int_0^{2\pi}\frac{d\theta}{A+C\sin\theta}
=\frac1{\sqrt{A^2-C^2}}.
\]
For completeness, one may integrate over $(-\pi,\pi)$ and put $z=\tan(\theta/2)$ to obtain
\[
\int_{-\pi}^{\pi}\frac{d\theta}{A+C\sin\theta}
=2\int_{-\infty}^{\infty}\frac{dz}{A(1+z^2)+2Cz}
=\frac{2\pi}{\sqrt{A^2-C^2}}.
\]
Here $A>|C|$ for every $y\ge0$. Also, for $C\ne0$,
\[
\frac1{2\pi}\int_0^{2\pi}\frac{\sin\theta}{A+C\sin\theta}\,d\theta
=\frac1C\left(1-\frac{A}{\sqrt{A^2-C^2}}\right),\qquad
A^2-C^2=\frac{D(y)}{16}.
\]
The mean of $\sin\theta$ is zero. Taking the mean of the preceding decomposition after multiplication by $\sin\theta$ therefore gives
\[
m(y)=\frac{4y}{(1-y)^2}
\left(\frac{2(1+y)}{\sqrt{D(y)}}-1\right).
\]
Since $4(1+y)^2-D(y)=(1-y)^2$, rationalizing the numerator yields~\eqref{explicit-mean}. At $y=1$ the original integral is the mean of $r(\theta)\sin\theta$, namely $1/8$, agreeing with that formula. At $y=0$ it is the mean of $\sin\theta$, namely zero.

For $y>0$, define
\[
H(y)=\frac{8m(y)}{\sqrt y}
=\frac{32\sqrt y}{\sqrt{D(y)}\bigl(2+2y+\sqrt{D(y)}\bigr)}.
\]
We claim that $H(y)=1$ has exactly two roots, both simple, one equal to $1$ and the other $\rho\in(0,1)$. To prove this, write $y=e^x$ and set
\[
d(x)=\log D(e^x),\qquad
j(x)=\log\bigl(2+2e^x+\sqrt{D(e^x)}\bigr).
\]
The function $d$ is strictly convex, as direct differentiation gives
\[
d''(x)=\frac{30e^x+36e^{2x}+30e^{3x}}{D(e^x)^2}>0.
\]
The function $j$ is convex as well. Its argument is the sum of three positive log-convex functions, $2$, $2e^x$ and $\exp(d(x)/2)$. For positive twice differentiable functions $f_i$, the identity
\[
(\log\textstyle\sum_i f_i)''
=\sum_i p_i(\log f_i)''
+\sum_i p_i\left((\log f_i)'-\sum_jp_j(\log f_j)'\right)^2,
\qquad p_i=\frac{f_i}{\sum_j f_j},
\]
verifies the assertion. Therefore
\[
\psi(x):=\log H(e^x)=\log32+\frac x2-\frac12d(x)-j(x)
\]
has $\psi''(x)<0$ for every $x$. We spell out the endpoint and derivative information needed to count its zeros. Since $D(1)=D'(1)=16$, one has $d'(0)=1$ and $j'(0)=1/2$. Together with $H(1)=1$, these give $\psi(0)=0$ and
\[
\psi'(0)=\frac12-\frac12d'(0)-j'(0)=-\frac12.
\]
The explicit formula for $H$ also gives
\[
\lim_{y\downarrow0}\frac{H(y)}{\sqrt y}
=\lim_{y\to\infty}y^{3/2}H(y)
=\frac{32}{\sqrt3(2+\sqrt3)}.
\]
Thus $\psi(x)\to-\infty$ at both ends of the real line. Since $\psi'(0)<0$, $\psi$ is positive immediately to the left of zero, and hence has a negative zero by continuity. A strictly concave function has at most two zeros: a third would contradict strict concavity at the middle zero. Write the negative zero as $\log\rho$. The mean value theorem on $[\log\rho,0]$ gives a point where $\psi'=0$; since $\psi'$ is strictly decreasing, $\psi'(\log\rho)>0>\psi'(0)$. Both zeros are therefore simple, and they are precisely $\log\rho<0$ and $0$. In fact,
\[
\rho=(\sqrt5-2)^2=9-4\sqrt5.
\]
Indeed $D(\rho)=64\rho$ and $1+\rho+4\sqrt\rho=2$, which give $H(\rho)=1$ directly.

For $y>0$,
\[
G_\infty(By)=By\bigl(H(y)^2-1\bigr).
\]
Thus the positive zeros of $G_\infty$ are exactly $B\rho$ and $B$, both simple. Indeed, at a root $y$ of $H-1$ one has
\[
G_\infty'(By)=2yH'(y)=2\psi'(\log y).
\]
Strict concavity gives $\psi'(\log\rho)>0$, while $\psi'(0)=-1/2$; hence $G_\infty'(B\rho)>0$ and $G_\infty'(B)=-1$. At zero,~\eqref{explicit-mean} gives $|m(y)|\le Cy$ for $0\le y\le1$, with a constant $C>0$, so $G_\infty(0)=0$ and $G_\infty'(0)=-1$. The limiting curve therefore has precisely three simple zeros on $[0,\infty)$, counting the endpoint zero.

\emph{Step 3: exclusion of all additional roots.}
For large $k$, the coefficients $c_k$ are uniformly positive and $h_k$ is uniformly bounded in $L^2$. By~\eqref{Fbound} there is $C>0$, independent of $k$, such that $F_k(t)\le C/t^2$ for $t>0$. Hence every positive root of $G_k$ satisfies $t^3\le C$. Choose $T>\max\{B,C^{1/3}\}$. Choose disjoint closed intervals $I_0=[0,\varepsilon]$, $I_1$ and $I_2$ around $0$, $B\rho$ and $B$, respectively, within $[0,T]$. Take them small enough that $|G_\infty'|$ is bounded away from zero on each interval, with signs $-,+,-$. Remove their interiors relative to $[0,T]$ and set
\[
K=[0,T]\setminus\bigl([0,\varepsilon)\cup I_1^\circ\cup I_2^\circ\bigr).
\]
This set is compact and contains no zero of $G_\infty$, so $\min_K|G_\infty|>0$. Convergence~\eqref{limit-energy} excludes roots of $G_k$ on $K$ and makes $G_k$ strictly monotone on each $I_i$, for all sufficiently large $k$.
More precisely, if $\delta=\min_K|G_\infty|$ and
$\eta=\min_{I_0\cup I_1\cup I_2}|G_\infty'|$, then both numbers are positive.
Choose $k$ so that $\|G_k-G_\infty\|_\infty<\delta/2$ and
$\|G_k'-G_\infty'\|_\infty<\eta/2$ on $[0,T]$.
The first inequality preserves nonvanishing on $K$; the second preserves the derivative sign on every $I_i$. Uniform convergence of the functions alone would not exclude additional roots near a limiting root.

The exact roots $\mu_k\to0$ and $\nu_k\to B$ belong to the first and third intervals. In particular, the existence of a root in $I_0$ does not follow from a sign change at the limiting endpoint $t=0$; it follows from the explicitly constructed positive root $\mu_k$. The first root is strictly positive for every sufficiently large finite $k$, since $\mu_k=\|\nabla u_k\|_2^2>0$. The endpoint zero of the limiting curve therefore produces a genuine positive-energy solution, not the zero solution: indeed $G_k(0)=F_k(0)>0$ because $h_k\ne0$. 

Because $G_\infty$ has a simple zero at $B\rho$, its values at the two endpoints of $I_1$ have opposite signs; uniform convergence preserves those signs and gives a root of $G_k$ in $I_1$. Thus each interval contains exactly one root, all simple, and the uniform bound excludes roots beyond $T$. 

Shrinking the middle interval around $B\rho$ shows that its root converges to $B\rho$, which proves the energy limits recorded in Corollary~\ref{construction-limits}. Lemma~\ref{reduction} proves that there are exactly three solutions. At each root $d(t)=1-F_k'(t)=-G_k'(t)\ne0$, so Proposition~\ref{linearization} proves nondegeneracy. Choosing $k$ still larger enforces~\eqref{ballviol} and the differential condition from Lemma~\ref{ball}.

\end{proof}

The proof also determines the energy limits of the three solutions in the explicit construction.
\begin{corollary}\label{construction-limits}
For every sufficiently large $k$ in Lemma~\ref{ball}, the three ordered solution energies satisfy
\[
t_{1,k}=\mu_k\to0,\qquad
t_{2,k}\to(9-4\sqrt5)\nu_*,\qquad
t_{3,k}=\nu_k\to\nu_*>0.
\]
\end{corollary}
\begin{proof}
In the proof of Theorem~\ref{realization-three}, the first and third roots are exactly $\mu_k$ and $\nu_k$. The middle root converges to $B\rho$, where $B=\nu_*$ and $\rho=9-4\sqrt5$.
\end{proof}

\section{Further remarks}\label{sec:conclusion}

Positive spatially homogeneous affine diffusion enforces uniqueness for every prescribed source. Theorem~\ref{realization-three} shows that variation of the coefficient ratio can instead produce exactly three solutions, settling the multiplicity question left by~\cite{RSS}. Theorem~\ref{main} characterizes the coefficients for which uniqueness survives for every source, and Theorem~\ref{count} describes the full amplitude count for each source direction.

The nonuniqueness intervals are determined implicitly by the scalar energy curve. Exactly three solutions for a fixed source do not require a global single-pair geometry, and singular linearizations need not be folds. Optimal constants in coefficient-only estimates, the realization of arbitrary turning-point configurations, and constructions with arbitrarily many solutions remain open directions.

\end{document}